\documentclass[12pt, a4paper]{amsart}
\usepackage{amsmath,amssymb,amsfonts,graphicx,array}
\IfFileExists{MnSymbol.sty}{\usepackage{MnSymbol}}{}
\usepackage{enumitem,tikz}
\usepackage[numbers,sort&compress]{natbib}

\topskip  
\numberwithin{equation}{section}
\newtheorem{theorem}{Theorem}[section]
\newtheorem{lemma}[theorem]{Lemma}

\title{A combinatorial approach to the criterion for apwenian sequences}

\author{Lihong Yang}
\address{Institute for Advanced Study in Mathematics,
Harbin Institute of Technology,
Heilongjiang 150001, P.R. China}
\email{lihong.yang.math@gmail.com}
\address{I.R.M.A., UMR 7501, Universit\'e de Strasbourg
et CNRS, 7 rue Ren\'e Descartes, F-67084 Strasbourg, France}
\email{lihong.yang@unistra.fr}



\date{November 18, 2026}

\begin{document}

\begin{abstract}

Guo, Han, and Wu proved that a $0$--$1$ sequence $(c_n)_{n\geq0}$ with $c_0=1$ is apwenian if and only if $c_n\equiv c_{2n+1}+c_{2n+2}\pmod2$ for every $n\geq0$.
We give a combinatorial proof of this criterion in terms of weighted Motzkin paths.
\end{abstract}

\maketitle
\displaywidowpenalty=10000

\makeatletter
\newcommand{\motzkin}[1]{%
  \begin{tikzpicture}[
    x=0.16cm,
    y=0.16cm,
    baseline=-0.5ex,
    line width=0.5pt,
    line cap=round,
    line join=round
  ]
    \def\mplength{0}%
    \@tfor\mpstep:=#1\do{%
      \edef\mplength{\number\numexpr\mplength+1\relax}%
    }%

    \coordinate (mp) at (0,0);
    \def\mpindex{0}%

    \@tfor\mpstep:=#1\do{%
      \edef\mpindex{\number\numexpr\mpindex+1\relax}%

      \if U\mpstep
        \def\mpheight{1}%
      \else
        \if D\mpstep
          \def\mpheight{-1}%
        \else
          \def\mpheight{0}%
        \fi
      \fi

      \def\mpcolor{black}%
      \ifnum\mplength=7
        \ifnum\mpindex=4
          \def\mpcolor{red}%
        \fi
      \fi
      \ifnum\mplength=8
        \ifnum\mpindex=4
          \def\mpcolor{red}%
        \fi
        \ifnum\mpindex=5
          \def\mpcolor{red}%
        \fi
      \fi

      \draw[draw=\mpcolor]
        (mp) -- ++(1,\mpheight) coordinate (mp);
    }%
  \end{tikzpicture}%
}
\makeatother

\section{Introduction}
Let $\mathbb{F}$ be a field and $x$ be an indeterminate.
Let ${\bf a}= (a_0, a_1, a_2, \dots)$ be a sequence over a field $\mathbb{F}$ and let $f(x) = \sum_{n=0}^{\infty} a_n x^n$ be its generating function.
The Hankel determinant of the sequence ${\bf a}$ (or the formal power series $f$) order $n$ ($n \ge 1$) is
$$
H_n ({\bf a}) :=
\left|
\begin{matrix}
 a_0 & a_{1} & \ldots & a_{n-1} \\
a_{1} & a_{2} & \ldots & a_{n} \\
 \vdots  & \vdots  & \ddots &
 \vdots  \\
a_{n-1} & a_{n} & \ldots & a_{2n-2}
\end{matrix}
\right|
= \det{(a_{i+j})_{0 \le i, j \le n-1}}.
$$
Hankel determinants can be evaluated from the coefficients of the Jacobi continued fraction expansion of the corresponding generating function~\cite{Krattenthaler05, Han15}.
On the other hand, Jacobi continued fractions can be interpreted in terms of weighted Motzkin paths \cite{Flajolet80, Viennot1982}.
It is therefore natural to study Hankel determinants by means of Motzkin paths.
Recall that a {\em Motzkin path} of length $n\geq0$ is a lattice path from $(0,0)$ to $(n,0)$ consisting of up steps $U=(1,1)$, down steps $D=(1,-1)$ and horizontal steps $H=(1,0)$, which never goes below the $x$-axis.
Motzkin paths have also been used to enumerate standard Young tableaux~\cite{EuFuHouHsu2013} and to study permutation statistics~\cite{EuFuLo2024}.

Hankel determinants also play an important role in the study of rational approximation.
In 1998, Allouche, Peyrière, Wen, and Wen  \cite{APWW98} studied the Hankel determinants of the Thue-Morse sequence $\mathbf{t}$ which is a famous $2$-automatic sequence.
Using sixteen simultaneous recurrence relations discovered and studied by Wen and Wen,\linebreak[3] they proved that the $\{-1,1\}$-valued Thue--Morse sequence $\mathbf{t}$ satisfies, for every $n\geq1$,
$$
\frac{H_n(\mathbf{t})}{2^{n-1}} \equiv 1 \pmod{2},
$$
In particular, all these Hankel determinants are nonzero.
Hankel determinants are also related to the linear complexity of binary sequences.
Niederreiter~\cite{Niederreiter88} characterized sequences with a perfect linear complexity profile (PLCP) in terms of continued fractions whose partial quotients all have degree $1$.
Allouche, Han, and Niederreiter~\cite[Theorem~9]{AlloucheHanNiederreiter} showed that, up to indexing, these sequences are precisely the apwenian sequences.

Apwenian sequences were first introduced in \cite{FuHan16} in the $\{-1,1\}$ setting, following the work of Allouche et al.~\cite{APWW98}.
In 2021, Guo, Han, and Wu~\cite{Guo-Han-Wu21} considered $0$-$1$ apwenian sequences.
A sequence $\mathbf{c} = (c_0, c_1, c_2, \dots) \in \{0, 1\}^{\infty}$ is called an \emph{apwenian} sequence if for all $n \ge 1$,
    $$
    H_n({\bf c}) \equiv 1 \pmod{2}.
    $$
   They proved that the period-doubling sequence is the only purely automatic apwenian sequence over $\{0,1\}$.
They also established the following criterion for $0$--$1$ apwenian sequences. 

\begin{theorem}[{\cite[Theorem 1.5]{Guo-Han-Wu21}}]\label{thm:apwenian}
Let $\mathbf{c} = (c_0, c_1, c_2, \dots ) \in \{0, 1\}^{\infty}$ such that $c_0=1$. Then $\mathbf{c}$ is a $0$-$1$ apwenian if and only if for all $n\geq0$,
$$
c_n\equiv c_{2n+1}+c_{2n+2}\pmod2.
$$
\end{theorem}

In this paper, we give a combinatorial proof of Theorem~\ref{thm:apwenian} in terms of Motzkin paths.
In Section~\ref{sec:preliminaries}, we recall the correspondence between Jacobi continued fractions and weighted Motzkin paths.
The proof of Theorem~\ref{thm:apwenian} is given in Section~\ref{sec:proof}.

\section{Preliminary}\label{sec:preliminaries}
Recall definition, basic properties on Motzkin path, $J$-fraction from \cite{Flajolet80, Han15, Krattenthaler05, Viennot1982}.
Let $P=(p_0,p_1,\dots,p_n)$ be a Motzkin path of length $n$.
For $0\leq j\leq n$, let $h_j$ denote the height of the vertex $p_j$, so that $p_j=(j,h_j)$.
In particular, $h_0=h_n=0$.
Denote by $\mathcal{M}_n$ the set of all Motzkin paths of length $n$.
We now assign weights to their steps.
Let $\mathbf{u}=(u_j)_{j\geq1}$ and $\mathbf{v}=(v_j)_{j\geq0}$ be sequences over a field
$\mathbb{F}$.
For a Motzkin path $P$, assign to each step $s$ the weight
$$
w(s)=
\begin{cases}
1, & \text{if $s$ is an up step},\\
u_{h+1}, & \text{if $s$ is a horizontal step at height $h$},\\
v_h, & \text{if $s$ is a down step from height $h$ to height $h-1$}.
\end{cases}
$$
The weight $w(P)$ of a path $P$ is the product of the weight of all its steps, with the empty path having weight $1$.
The weight of a set of paths is the sum of the total weights of all the paths.

The generating function of these weighted paths is given by a Jacobi continued fraction.
Recall that the Jacobi continued fraction attached to $(\mathbf{u},\mathbf{v})$, or $J$-fraction, for short, has the form
\begin{equation}\label{eq:Jfraction}
f(x)=\frac{v_0}{
  1-u_1x-\dfrac{v_1x^2}{
  1-u_2x-\dfrac{v_2x^2}{
  1-u_3x-\cdots}}}.
\end{equation}
The $J$-fraction of a given power series $f \in \mathbb{F}[[x]]$ exists if and only if all the Hankel determinants $H_n(f)$ are nonzero.
Moreover, Hankel determinants can be calculated from the $J$-fraction by means of the following fundamental relation:
\begin{equation}\label{eq:hankeljacobi}
H_n(f)=v_0^n v_1^{n-1}v_2^{n-2} \cdots v_{n-2}^2v_{n-1}.
\end{equation}

Let $m_n$ denote the sum of the weights of all Motzkin paths of length $n$, with $m_0=1$, that is,
$$
m_n=\sum_{P\in\mathcal{M}_n}w(P).
$$
Flajolet~\cite{Flajolet80} showed that the generating function
$$
M(x)=\sum_{n\geq0}m_nx^n
$$
is given by the $J$-fraction \eqref{eq:Jfraction} with $v_0=1$.
In what follows, we consider the case where $v_j=1$ and $u_j\in\{0,1\}$ for all $j\geq1$.
Given a binary sequence $\mathbf{u}=(u_j)_{j\geq1}$, denote by $\mathcal{A}_n(\mathbf{u})$ the set of Motzkin paths of length $n$ whose horizontal steps occur only at heights $h$ with $u_{h+1}=1$.
In particular, $\mathcal{A}_0(\mathbf{u})$ consists of the empty path.
Clearly, a Motzkin path has weight $1$ if it belongs to $\mathcal{A}_n(\mathbf{u})$ and $0$ otherwise.
Hence, over the integers, we have $m_n=|\mathcal{A}_n(\mathbf{u})|$ and
\begin{equation}\label{eq:allowed-path-gf}
\sum_{n\geq0}|\mathcal{A}_n(\mathbf{u})|x^n
=\frac{1}{
  1-u_1x-\dfrac{x^2}{
  1-u_2x-\dfrac{x^2}{
  1-u_3x-\cdots}}}.
\end{equation}

\section{Proof of Theorem~\ref{thm:apwenian}}\label{sec:proof}
Before proving Theorem~\ref{thm:apwenian}, we introduce some notation and establish a lemma on Motzkin paths

\pagebreak[3]
Let $P=s_1s_2\cdots s_n\in\mathcal{A}_n(\mathbf{u})$ with $n\geq1$, where $s_i$ denotes the $i$-th step.
We call the prefix $M=s_1\cdots s_{\lfloor(n-1)/2\rfloor}$ the \emph{initial segment} of $P$.
Denote by $M^*$ the step word obtained by reversing the order of the steps of $M$ and interchanging $U$ and $D$, while leaving $H$ unchanged.
We call $P$ \emph{symmetric} if
$$
P=
\begin{cases}
M s_{k+1}M^*, & \text{if $n=2k+1$},\\
M s_{k+1}s_{k+2}M^*, & \text{if $n=2k+2$}.
\end{cases}
$$
In other words, the first $k$ steps and the last $k$ steps are mirror images of each other with respect to the vertical line $x=n/2$.
In particular, when $n=2k+1$, the central step is necessarily horizontal, so $s_{k+1}=H$.
The empty path is also regarded as symmetric.
Denote the sets of symmetric and nonsymmetric paths in $\mathcal{A}_n(\mathbf{u})$ by $\mathcal{S}_n(\mathbf{u})$ and $\mathcal{O}_n(\mathbf{u})$, respectively.
Thus,
$$
\mathcal{A}_n(\mathbf{u})
=\mathcal{S}_n(\mathbf{u}) \cup\mathcal{O}_n(\mathbf{u}).
$$
For example, if $u_1=u_2=1$, then $P=HUHHHDH$ belongs to $\mathcal{S}_7(\mathbf{u})$, with $M=HUH$, $s_4=H$ and $M^*=HDH$.

\begin{lemma}\label{lem:path-parity}
For every $\mathbf{u}\in\{0,1\}^{\mathbb N}$ and every $n\geq0$,
$$
|\mathcal{A}_n(\mathbf{u})| \equiv |\mathcal{A}_{2n+1}(\mathbf{u})| + |\mathcal{A}_{2n+2}(\mathbf{u})| \pmod2.
$$
\end{lemma}

\begin{proof}
Let $\mathbf{u}\in\{0,1\}^{\mathbb N}$ and $n\geq0$.
Throughout the proof, we suppress $\mathbf{u}$ from the notation.
We first classify the symmetric paths.
For a path $P\in\mathcal{S}_{2n+1}\cup\mathcal{S}_{2n+2}$, let $M$ be its initial segment and let $h$ be the height of the endpoint of $M$.
Since $M$ has length $n$, we have $0\leq h\leq n$.

If $P\in\mathcal{S}_{2n+1}$, symmetry implies that the central step is horizontal, so the path has the form $P = MHM^*$.
This step is allowed precisely when $u_{h+1}=1$.
If $P\in\mathcal{S}_{2n+2}$, symmetry implies that the two central steps are $HH$, $UD$ or $DU$.
We distinguish two cases.
\begin{itemize}
    \item If $h=0$, the two central steps are either
    $HH$ or $UD$, since $DU$ would take the path below
    the $x$-axis.
    Denote the sets of such paths with central steps
    $HH$ and $UD$ by $\mathcal{S}_{2n+2}^{HH,0}$ and
    $\mathcal{S}_{2n+2}^{UD,0}$, respectively.

    \item If $h>0$, the two central steps may be
    $HH$, $UD$ or $DU$.
    Similarly, denote the corresponding sets by
    $\mathcal{S}_{2n+2}^{HH,+}$,
    $\mathcal{S}_{2n+2}^{UD,+}$ and
    $\mathcal{S}_{2n+2}^{DU,+}$, respectively.
\end{itemize}
In either case, $HH$ is allowed only when $u_{h+1}=1$.
Denote by
$$
\mathcal{S}_{2n+2}^{HH} = \mathcal{S}_{2n+2}^{HH,0} \cup \mathcal{S}_{2n+2}^{HH,+}
$$
the set of paths whose two central steps are $HH$.
We therefore have the disjoint decomposition
$$
\mathcal{S}_{2n+2} = \mathcal{S}_{2n+2}^{HH} \cup \mathcal{S}_{2n+2}^{UD,0} \cup \mathcal{S}_{2n+2}^{UD,+} \cup \mathcal{S}_{2n+2}^{DU,+}.
$$

\pagebreak[3]
For example, when $n=3$ and $u_1=u_2=u_3=u_4=1$, Table~\ref{tab:symmetric-paths} illustrates the above classification by listing all paths in $\mathcal{S}_7$ and $\mathcal{S}_8$.
Paths in the same row have the same initial segment $M$, and the central step or pair of steps is shown in red.
A dash indicates that the corresponding path would go below the $x$-axis.

\begin{table}[htbp]
\centering
\renewcommand{\arraystretch}{1.4}
\setlength{\tabcolsep}{8pt}
\begin{tabular}{cc|c|ccc}
\hline
$h$ & $M$
& $\mathcal{S}_7$
& \multicolumn{3}{c}{$\mathcal{S}_8$}\\
& & $MHM^\ast$
& $MHHM^\ast$ & $MUDM^\ast$ & $MDUM^\ast$\\
\hline
$0$ & \motzkin{HHH} & \motzkin{HHHHHHH} & \motzkin{HHHHHHHH} & \motzkin{HHHUDHHH} & --\\
$0$ & \motzkin{HUD} & \motzkin{HUDHUDH} & \motzkin{HUDHHUDH} & \motzkin{HUDUDUDH} & --\\
$0$ & \motzkin{UHD} & \motzkin{UHDHUHD} & \motzkin{UHDHHUHD} & \motzkin{UHDUDUHD} & --\\
$0$ & \motzkin{UDH} & \motzkin{UDHHHUD} & \motzkin{UDHHHHUD} & \motzkin{UDHUDHUD} & --\\
\hline
$1$ & \motzkin{HHU} & \motzkin{HHUHDHH} & \motzkin{HHUHHDHH} & \motzkin{HHUUDDHH} & \motzkin{HHUDUDHH}\\
$1$ & \motzkin{HUH} & \motzkin{HUHHHDH} & \motzkin{HUHHHHDH} & \motzkin{HUHUDHDH} & \motzkin{HUHDUHDH}\\
$1$ & \motzkin{UHH} & \motzkin{UHHHHHD} & \motzkin{UHHHHHHD} & \motzkin{UHHUDHHD} & \motzkin{UHHDUHHD}\\
$1$ & \motzkin{UUD} & \motzkin{UUDHUDD} & \motzkin{UUDHHUDD} & \motzkin{UUDUDUDD} & \motzkin{UUDDUUDD}\\
$1$ & \motzkin{UDU} & \motzkin{UDUHDUD} & \motzkin{UDUHHDUD} & \motzkin{UDUUDDUD} & \motzkin{UDUDUDUD}\\
\hline
\noalign{\vskip 4pt}
$2$ & \motzkin{HUU} & \motzkin{HUUHDDH} & \motzkin{HUUHHDDH} & \motzkin{HUUUDDDH} & \motzkin{HUUDUDDH}\\
$2$ & \motzkin{UHU} & \motzkin{UHUHDHD} & \motzkin{UHUHHDHD} & \motzkin{UHUUDDHD} & \motzkin{UHUDUDHD}\\
$2$ & \motzkin{UUH} & \motzkin{UUHHHDD} & \motzkin{UUHHHHDD} & \motzkin{UUHUDHDD} & \motzkin{UUHDUHDD}\\
\hline
\noalign{\vskip 4pt}
$3$ & \motzkin{UUU} & \motzkin{UUUHDDD} & \motzkin{UUUHHDDD} & \motzkin{UUUUDDDD} & \motzkin{UUUDUDDD}\\
\hline
\end{tabular}
\par\vspace{6pt}
\setlength{\captionindent}{0pt}
\caption{Symmetric paths of lengths $7$ and $8$
when $u_1=u_2=u_3=u_4=1$.}
\label{tab:symmetric-paths}
\end{table}

We now construct three bijections.

\begin{itemize}
\item For $P=MHM^*\in\mathcal{S}_{2n+1}$, let $\phi_1(P)=MHHM^*$.
Since the two central horizontal steps of $\phi_1(P)$ are at the same height as the central step of $P$, we have $\phi_1(P)\in\mathcal{S}_{2n+2}^{HH}$.
Clearly, the inverse map replaces $HH$ by $H$.
Hence $\phi_1$ is a bijection between $\mathcal{S}_{2n+1}$ and $\mathcal{S}_{2n+2}^{HH}$.

\item For $P=MUDM^*\in\mathcal{S}_{2n+2}^{UD,+}$, let $\phi_2(P)=MDUM^*$.
Notice that the endpoint of $M$ has a positive height.
Thus, replacing $UD$ by $DU$ does not take the path below the $x$-axis and leaves all horizontal steps unchanged. Reversing this procedure gives the inverse map.
Hence $\phi_2$ is a bijection between $\mathcal{S}_{2n+2}^{UD,+}$ and $\mathcal{S}_{2n+2}^{DU,+}$.

\item Given a path $P\in\mathcal{A}_n$, we obtain a path $\phi_3(P)=PUDP^*$ in $\mathcal{S}_{2n+2}^{UD,0}$ by appending $UD$ and then $P^*$ to $P$.
Notice that reflection preserves the heights of horizontal steps.
Conversely, given a path in $\mathcal{S}_{2n+2}^{UD,0}$, we can recover $P$ by taking its first $n$ steps. Hence $\phi_3$ is a bijection.
\end{itemize}

By the above three bijections and the decomposition of $\mathcal{S}_{2n+2}$, we have
$$
|\mathcal{S}_{2n+2}|
=|\mathcal{S}_{2n+1}|
+2|\mathcal{S}_{2n+2}^{UD,+}|
+|\mathcal{A}_n|.
$$
It follows that
$$
|\mathcal{S}_{2n+1}|+|\mathcal{S}_{2n+2}|
\equiv|\mathcal{A}_n|\pmod2.
$$
On the other hand, reflection preserves the heights of horizontal steps and pairs each nonsymmetric path with its distinct reflection.
Hence $|\mathcal{O}_r|$ is even and $|\mathcal{A}_r| \equiv |\mathcal{S}_r| \pmod2$ for $r\geq0$.
Taking $r=2n+1$ and $r=2n+2$, we obtain
$$
|\mathcal{A}_{2n+1}|+|\mathcal{A}_{2n+2}|
\equiv|\mathcal{A}_n|\pmod2.
$$
The case $n=0$ is included by taking $M$ and $P$ to be empty. This completes the proof.
\end{proof}

Now we are ready to prove Theorem~\ref{thm:apwenian}.

\begin{proof}[Proof of Theorem~\ref{thm:apwenian}]
We first prove the necessity. 
Suppose that $\mathbf{c}$ is apwenian and let
$$
C(x)=\sum_{n\geq0}c_nx^n
$$
be its generating function over $\mathbb{F}_2$.
By definition, $H_n(C)=1$ in $\mathbb{F}_2$ for every $n\geq1$.
Hence $C(x)$ admits a $J$-fraction expansion over $\mathbb{F}_2$.
It follows from \eqref{eq:hankeljacobi} that $v_j=1$ for every $j\geq0$.
 Moreover, the coefficients $u_j$ form a binary sequence $\mathbf{u}=(u_j)_{j\geq1}$. Comparing this expansion with \eqref{eq:allowed-path-gf} modulo $2$, we obtain $c_\ell \equiv |\mathcal{A}_\ell(\mathbf{u})| \pmod2$ for $\ell \ge 0$.
By Lemma~\ref{lem:path-parity}, we have, for every $n\geq0$,
$$
c_n \equiv |\mathcal{A}_n(\mathbf{u})| \equiv |\mathcal{A}_{2n+1}(\mathbf{u})| +|\mathcal{A}_{2n+2}(\mathbf{u})| \equiv c_{2n+1}+c_{2n+2} \pmod2
$$

We now proceed to prove the sufficiency. Suppose that $\mathbf{c}=(c_r)_{r\geq0}$ is a $0$-$1$ sequence with $c_0=1$ satisfying, for $n\geq0$,
$$
c_n\equiv c_{2n+1}+c_{2n+2}\pmod2.
$$
We claim that there exists a binary sequence $\mathbf{u}=(u_j)_{j\geq1}$ such that, for every $\ell\geq0$,
\begin{equation}\label{eq:path-matching}
|\mathcal{A}_{\ell}(\mathbf{u})|\equiv c_{\ell}\pmod2.
\end{equation}
Recall that a horizontal step at height $h$ has weight $u_{h+1}$, and all up and down steps have weight $1$.
Notice that a horizontal step at height $h$ must be preceded by at least $h$ up steps and followed by at least $h$ down steps. Hence, a Motzkin path containing such a step has length at least $2h+1$.
It follows that $|\mathcal{A}_{\ell}(\mathbf{u})|$ depends only on $u_1, u_2, \dots, u_{\lfloor(\ell+1)/2\rfloor}$. 
We choose the weights successively by induction.
For $n=0$, we have $|\mathcal{A}_0|=c_0=1$.
Suppose that $u_1,u_2,\ldots,u_n$ have been chosen so that \eqref{eq:path-matching} holds for $0\leq\ell\leq2n$.
We next consider paths of length $2n+1$.
Among all Motzkin paths of length $2n+1$, only $U^nHD^n$ contains a horizontal step at height $n$, and its weight is $u_{n+1}$.
All the other paths have their horizontal steps below height $n$.
Denote by $B_n$ the number of these paths allowed by $u_1,u_2,\ldots,u_n$. Then 
$$
|\mathcal{A}_{2n+1}(\mathbf{u})|=B_n+u_{n+1}.
$$
Since $B_n$ and $B_n+1$ have opposite parity, we can uniquely choose $u_{n+1}\in\{0,1\}$ such that
$$
|\mathcal{A}_{2n+1}(\mathbf{u})| \equiv c_{2n+1}\pmod2.
$$
Notice that the choice of $u_{n+1}$ does not affect $|\mathcal{A}_{\ell}(\mathbf{u})|$ for $0\leq\ell\leq2n$.
For paths of length $2n+2$, the weights $u_1,u_2,\ldots,u_{n+1}$ already determine which paths
are allowed.
By Lemma~\ref{lem:path-parity}, the induction hypothesis and the choice of $u_{n+1}$, we have
$$
|\mathcal{A}_{2n+2}(\mathbf{u})|  \equiv |\mathcal{A}_n(\mathbf{u})| + |\mathcal{A}_{2n+1}(\mathbf{u})|\equiv c_n+c_{2n+1} \equiv c_{2n+2}\pmod2.
$$
Thus \eqref{eq:path-matching} holds for
$0\leq\ell\leq2n+2$.
Continuing in this way, we obtain a binary sequence $\mathbf{u}$ satisfying \eqref{eq:path-matching} for every $\ell\geq0$.
This proves the claim.

Let $m_{\ell}=|\mathcal{A}_{\ell}(\mathbf{u})|$.
By Flajolet's correspondence, the generating function of $\mathbf{m}=(m_{\ell})_{\ell \ge 0}$ has a $J$-fraction expansion with all numerator parameters equal to $1$.
By \eqref{eq:hankeljacobi}, we have $H_{\ell}(\mathbf{m}) = 1$ for $\ell \ge 1$.
Since $m_{\ell} \equiv c_{\ell} \pmod2$ for $\ell \ge 0$, we conclude that,
$$
H_{\ell}(\mathbf{c}) \equiv H_{\ell}(\mathbf{m}) \equiv 1\pmod2
$$
for every $\ell \ge 1$.
Hence $\mathbf{c}$ is apwenian. This completes the proof.
\end{proof}

\section*{Acknowledgments}
The author was supported by the China Scholarship Council [No.~202506120133]. 
The author is especially grateful to Guo-Niu Han for his guidance, helpful discussions, and valuable suggestions on this paper.

\end{document}